\documentclass[12pt,a4paper]{amsart}

\usepackage{amsmath,amsthm,amssymb,mathtools,amsfonts,mathrsfs}
\usepackage{xspace,xcolor}
\usepackage[breaklinks,colorlinks,citecolor=teal,linkcolor=teal,urlcolor=teal,pagebackref,hyperindex]{hyperref}
\usepackage[alphabetic]{amsrefs}
\usepackage{tikz-cd}
\usepackage[all]{xy}
\usepackage{bbm}
\usepackage{MnSymbol}
\usepackage{stmaryrd}

\usepackage[bbgreekl]{mathbbol}

\DeclareSymbolFontAlphabet{\mathbb}{AMSb}
\DeclareSymbolFontAlphabet{\mathbbl}{bbold}

\newtheorem{theorem}{Theorem}[section]

\newtheorem{proposition}[theorem]{Proposition}
\newtheorem{corollary}[theorem]{Corollary}

\newtheorem{lemma}[theorem]{Lemma}

\theoremstyle{definition} 
\newtheorem{defn}[theorem]{Definition}
\newtheorem{definition}[theorem]{Definition}

\newtheorem{remark}[theorem]{Remark}

\newcommand{\qu}{/\kern-.7ex/}
\newcommand{\lqu}{\backslash \kern-.7ex \backslash}%left
\newcommand{\on}{\operatorname}

\newcommand{\NE}{\on{NE}}

\title[Rel MS  for nef anticanonical and instanton corrections]{Relative mirror symmetry  for varieties with nef anticanonical class and instanton corrections}

\author{Fenglong You}
\address{School of Mathmatical Sciences \\ University of Nottingham, \\University Park \\Nottingham, NG7 2RD \\United Kingdom.}
\email{fenglong.you@nottingham.ac.uk}

\thanks{}


\begin{document}
\date{\today}

\begin{abstract} 
We consider a log Calabi--Yau pair $(X,D)$, where $-K_X$ is nef and $D=\sum_{i=1}^m D_i$ is snc. We study the $I$-function of the pair $(X,D)$. When $D_i$ is not nef, it comes with an additional mirror map associated with $D_i$. We provide an enumerative meaning of this mirror map in terms of relative invariants of the bundle $(Y_i:=\mathbb P(\mathcal O_{D_i}\oplus N_{D_i/X}),D_0)$ which can be considered as counting disk in $N_{D_i/X}=Y_i\setminus D_0$. In the toric case, these relative invariants coincide with the instanton corrections (open invariants) studied in \cite{CLLT} and we recover the instanton corrected mirror potential for semi-Fano toric varieties.
\end{abstract}

\maketitle 

\tableofcontents

\section{Introduction}

Let $X$ be a smooth projective variety with $-K_X$ nef and $D=\sum_{i=1}^m D_i$ be an snc anticanonical divisor of $X$. We study the relative mirror symmetry of the pair $(X,D)$. A mirror theorem was studied in \cite{TY20b} when $D_i$'s are nef. The (small) relative $I$-function $I_{(X,D)}(y,\tau_{0,2},z)$ is:
\begin{align}\label{I-function}
\sum_{\beta\in \on{NE}(X)} J_{X, \beta}(\tau_{0,2},z)y^{\beta}\prod_{i=1}^m\prod_{0< a\leq D_i\cdot\beta}(D_i+az)\prod_{\text{if }D_i\cdot\beta>0}\frac{1}{D_i+(D_i\cdot\beta)z}[1]_{ -D_i\cdot\beta},
\end{align}
where $\tau_{0,2}\in H^2(X)$.
When $-K_X-\sum_{i=1}^m D_i$ is nef, the relative mirror theorem of \cite{TY20b} specializes to the following
\[
J_{(X,D)}(q,\tau(y),z)=I_{(X,D)}(y,\tau_{0,2},z).
\]
The possibly non-trivial mirror map $\tau(y)$ can be computed by extracting the $z^0$-coefficient of the $I$-function.

The case where $D_i$'s are not necessary nef was studied in \cite{You25} via degeneration. The difference comes from extra contributions of the counting of curves that are mapped into $D_i$ when $D_i$ is not nef. This is captured by mirror maps associated with $D_i$.
 For the small relative $I$-function in the Fano case, such a mirror map is trivial. In this paper, we give a detailed examination of the mirror map in the nef anticanonical case. The relative $I$-function is of the form
\begin{equation}\label{intro-rel-I-func}
\begin{split}
\sum_{\beta\in \on{NE}(X)} J_{X, \beta}(\tau_D,z)  y^{\beta}\left(\prod_{i=1}^m\frac{\prod_{ a\leq D_i\cdot\beta}(D_i+az)}{\prod_{ a\leq 0}(D_i+az)}\right)
\cdot\prod_{i:D_i\cdot\beta>0}\frac{1}{D_i+D_i\cdot\beta z}[1]_{ -D\cdot\beta},
\end{split}
\end{equation} 
where $\tau_{D}=\sum_{i=1}^m \tau_{D_i}$ and $\tau_{D_i}$ is the mirror map in $D_i$, that is, the mirror map for the pair $(Y_i:=\mathbb P(\mathcal O_{D_i}\oplus N_{D_i/X}),D_{i0})$.

We show that the following are the same
\begin{itemize}

\item The inverse of the mirror maps in the divisor $D_i$, which we computed in (\ref{mirror-map-D-i}), in the relative mirror theorem in \cite{You25}.

\item A generating function of one-point relative Gromov--Witten invariants of  the relative-local model $(Y_i,D_{i0})$:
\begin{align}
1+\delta_i^{\on{rel}}(q):=1+\sum_{\beta\in \NE(D_i)}\langle [\on{pt}]_1\rangle_{0,1,\beta+(D_i\cdot \beta)f_i}^{(Y_i,D_{i0})}q^\beta q_{i0}^{D_i\cdot\beta}.
\end{align}

\item If $X$ is toric and $D$ is its toric boundary, the instanton correction of $X$ computed in \cite{CLLT}. 

\end{itemize}

Now we explain these results in more detail. We give an enumerative meaning of the mirror map in $D_i$ for varieties with nef anticanonical class in terms of the relative Gromov--Witten invariants of $(Y_i,D_{i0})$. 
\begin{theorem}[=Theorem \ref{thm-enumerative-meaning-rel}]\label{intro-thm-enumerative-meaing-rel}
Let $X$ be a smooth projective variety with nef anticanonical class. The following identity gives an enumerative meaning of the mirror map in $D_i$ in terms of relative invariants of $(Y_i,D_{i0})$:
\begin{align*}
    1+\delta_i^{\on{rel}}(q)
    =\exp\left(-\sum_{\substack{\beta\in \NE(D_i):\\d_i:=K_{D_i}\cdot\beta=c_1(N_{D_i/X})\cdot\beta\leq -2}} y^\beta y_{i0}^{d_i} \langle [\on{pt}]\psi^{-d_i-2}\rangle_{0,1,\beta}^{D_i} (-1)^{-d_i-1}(-d_i-1)!\right),
\end{align*}
where $q$ and $y$ are related via the change of variables (\ref{mirror-map-q-y}).
\end{theorem}

Heuristically, these relative invariants can be considered as counting disks in $Y_i\setminus D_{i0}=N_{D_i}$. These should be considered as instanton corrections associated with the divisor $D_i$ or instanton corrections for $N_{D_i}$.  In the toric case, instanton corrections are generating functions of genus zero open Gromov--Witten invariants of $X$ associated with toric divisors $D_i$. One may expect that these open invariants are the same as the relative invariants of $(Y_i,D_{i0})$. Indeed, we have
\begin{theorem}[=Theorem \ref{thm-open-closed}]\label{intro-thm-open-closed}
For semi-Fano toric varieties, we have the following open-closed duality:
\[
1+\delta_i^{\on{rel}}(q)=\exp\left(-g_i(y)\right)=1+\delta_i^{\on{open}}(q),
\]
where
\[
g_i(y):=\sum_{\substack{c_1(X)\cdot \beta=0,D_i\cdot \beta<0\\ D_j\cdot \beta\geq 0, \forall j\neq i}} \frac{(-1)^{D_i\cdot\beta-1}(-D_i\cdot \beta-1)!}{\prod_{j=1, j\neq i}^m (D_j\cdot \beta)!}y^\beta
\]
and $q$ and $y$ are related via the change of variables (\ref{toric-mirror map}).
\end{theorem}

\begin{remark}
    The change of variables in Theorem \ref{intro-thm-open-closed} and the change of variables in Theorem \ref{intro-thm-enumerative-meaing-rel} are not the same, so the formulas in these two theorems are expressed in different coordinates. 
\end{remark}

 Hence, we provide an enumerative meaning of the mirror maps for semi-Fano toric varieties in terms of relative Gromov--Witten invariants. This is a result that we promised in the first arXiv version of \cite{You20}*{Remark 5.2}. So, Theorem \ref{intro-thm-open-closed} may be considered as a long overdue sequel to \cite{You20}. Although some calculations were known at that time, the geometric meaning was not quite direct. A better set-up and the geometrical meaning only became clear to us recently. 

This is also a better result than we promised in \cite{You20} as we now work on the relative mirror symmetry beyond the toric setting. Theorem \ref{intro-thm-enumerative-meaing-rel} provides an enumerative meaning of the mirror map in the general setting and is expected to be the instanton corrections/open invariants in general. We expect that these relative invariants are equal to certain open invariants of $N_{D_i}$.

Furthermore, we can replace the potential
\[
W=\sum_{i=1}^m \vartheta_{\vec e_i}
\]
for the pair $(X,D)$ by the potential with instanton corrections
\[
\tilde W=\sum_{i=1}^m \tilde{\vartheta}_{\vec e_i},
\]
where
\[
\tilde{\vartheta}_{\vec e_i}=\left(1+\delta_i^{\on{rel}}(q)\right)\vartheta_{\vec e_i}.
\]

Suppose $X$ is a semi-Fano toric variety and $D$ is its full toric boundary. If we consider the potential $
W=\sum_{i=1}^m \vartheta_{\vec e_i}
$
simply using logarithmic or orbifold theta functions, we only recover the Hori--Vafa potential for toric varieties. An interesting part of our set-up is that we can recover the instanton corrected mirror potential for toric varieties.
\begin{theorem}[=Theorem \ref{thm-corrected-potential}]
For a semi-Fano toric variety $X$. The potential
\[
\tilde W:=\sum_{i=1}^m\tilde{\vartheta}_{\vec e_i}
\]
coincides with the instanton corrected potential in \cite{CLLT}.
\end{theorem}

In Section \ref{sec:toric-revisit}, we explain that, for a semi-Fano toric variety with its full toric boundary, the relative mirror theorem is compatible with the mirror theorem for the toric variety proved in \cite{Givental98}. The mirror map in a toric divisor $D_i$ is exactly the instanton correction associated with this divisor. However, we do not claim that this gives a new proof of the mirror theorem for toric varieties. This claim is a circular reasoning because the proof of the relative mirror theorem relies on the mirror theorem for toric varieties \cite{Givental98} and toric bundles \cite{Brown}, \cite{JTY}. 

On the other hand, Theorem \ref{intro-thm-enumerative-meaing-rel} holds in a more general setting without assuming any torus action of $X$. One can also solve the $J$-function of $X$ in terms of invariants of $(X,D)$. Then consider the $I$-function as a hypergeometric modification of the $J$-function of $(X,D)$ composing with the relative mirror map. Then the $J$-function and the $I$-function of $X$ are related by the mirror maps in $D_i$.

\section{Preliminary in orbifold Gromov--Witten theory}

We briefly review the orbifold Gromov--Witten invariants associated with an snc divisor $(X,D)$, where $X$ is a smooth projective variety and
\[
D=D_1+\ldots+D_m
\]
is an snc divisor with irreducible components $D_1,\ldots, D_m$.  We refer the reader to \cite{TY20b} and \cite{TY20c} for more details.

We first introduce some notation.
\begin{itemize}
\item \[
D_I:=\cap_{i\in I} D_i,
\]
for any index set $I\subseteq\{1,\ldots, m\}$.

\item \[
I_{\vec k}:=\{i:k_i\neq 0\}\subseteq \{1,\ldots,m\},
\]
for any vector 
\[
\vec k=(k_1,\ldots,k_m)\in \mathbb Z^m.
\]
We denote
\[
D_{\vec k}:=D_{I_{\vec k}}:=\cap_{i:k_i\neq 0}D_i \quad D_{\vec 0}:=X.
\]
\end{itemize}

For 
\[
\vec r=(r_1,\ldots,r_m)\in (\mathbb Z_{\geq 0})^m
\]
with $r_i$'s pairwise coprime, we consider the multi-root stack
\[
X_{D,\vec r}:=X_{(D_1,r_1),\ldots,(D_m,r_m)}.
\]

Following \cite{TY20c}*{Definition 18}, the orbifold Gromov-Witten invariants of $(X,D)$ are defined as the limits of the corresponding genus zero orbifold Gromov-Witten invariants of $X_{D,\vec r}$.

Let \begin{itemize}
    \item $\gamma_j\in H^*(D_{I_{\vec k^j}})$, for $j\in\{1,2,\ldots,l\}$;
    \item $a_j\in \mathbb Z_{\geq 0}$, for $j\in \{1,2,\ldots,l\}$.
\end{itemize}
The genus zero orbifold Gromov-Witten invariants of $(X,D)$ are defined as
\begin{align}\label{inv-X-D}
    \left\langle [\gamma_1]_{\vec k^1}\bar{\psi}_1^{a_1},\ldots, [\gamma_l]_{\vec k^l}\bar{\psi_l}^{a_l} \right\rangle_{0,\{\vec k^j\}_{j=1}^l,\beta}^{(X,D)}:=\left(\prod_{i=1}^m r_i^{k_{i,-}}\right)\left\langle \gamma_1\bar{\psi}_1^{a_1},\ldots, \gamma_l\bar{\psi}_l^{a_l} \right\rangle_{0,\{\vec k^j\}_{j=1}^l,\beta}^{X_{D,\vec r}},
\end{align}
for sufficiently large $\vec r$, where
\begin{itemize}
\item the contact orders/ages are recorded in the vectors
\[
\vec k^j=(k_1^j,\ldots,k_m^j)\in \mathbb Z^m, \text{ for } j=1,2,\ldots,l,
\]
that satisfy the following condition:
\[
\sum_{j=1}^l k_i^j=\int_\beta[D_i], \text{ for } i\in\{1,\ldots,m\};
\]  
\item the class $\bar{\psi}_i$ is the pullback of the corresponding descendant class $\psi_i$ from $\overline{M}_{0,l+1,\beta}(X)$ under the forgetful map that forgets the orbifold structure;
\item \[
k_{i,-}:=\#\{j: k_i^j<0\}, \text{ for } i=1,2,\ldots, m,
\]
is the number of markings that have negative contact orders with the divisor $D_i$;
\item by \cite{TY20c}*{Corollary 16}, the RHS of (\ref{inv-X-D}) is independent of $\vec r$ when $r_i$ are sufficiently large. 
\end{itemize}
 
The state space for the pair $(X,D)$ is 
\[
\mathfrak H:=\bigoplus_{\vec s\in \mathbb Z^m}\mathfrak H_{\vec s}:=\bigoplus_{\vec s\in \mathbb Z^m}H^*(D_{\vec s}).
\]

\begin{defn}\label{def-relative-J-function}
The $J$-function for the snc pair $(X,D)$ is defined as
\[
J_{(X,D)}(\tau,z)=z+\tau+\sum_{\substack{(\beta,l)\neq (0,0), (0,1)\\ \beta\in \on{NE(X)}}}\sum_{k,\vec s}\frac{t^{\beta}}{l!}\left\langle \frac{T_{\vec s,k}}{z-\bar{\psi}},\tau,\ldots, \tau\right\rangle_{0,1+l, \beta}^{(X,D)}T_{-\vec s}^k,
\]
where $\tau=\tau_{0,2}+\tau^\prime\in  \mathfrak H$; $\tau_{0,2}\in H^2(X)\subset \mathfrak H_{\vec 0}$; $\tau^\prime\in \mathfrak H\setminus H^2(X)$; $\{T_{\vec s,k}\}$ is a basis of $\mathfrak H$; $\{T_{-\vec s}^k\}$ is the dual basis under the Poincar\'e pairing; $d_i:=D_i\cdot\beta$.
\end{defn}

\section{Iteration}\label{sec:iteration}

We briefly explain the iteration process for the relative $I$-function (\ref{intro-rel-I-func}) in the rank $2$ case. Higher rank cases work similarly. We consider the snc pair $(X,D=D_1+D_2)$.  Let $ P_i:=\mathbb P(\mathcal O_X\oplus \mathcal O_{X}(-D_i))$. The corresponding equivariant twisted $I$-function of $(P_{12},X_{1\infty}+X_{2\infty})$ by $\mathcal O(X_{1\infty})\oplus \mathcal O(X_{2\infty})$ is known, where
\[
P_{12}:=P_1\times_X P_2
\]
is an iterative $\mathbb P^1$-bundle over $X$; divisors $X_{1\infty}$ and $X_{2\infty}$ are infinity divisors pulled back from $P_1$ and $P_2$ respectively.
 We consider the intermediate theory of $(P_2,X_{2\infty }+D_1)$  twisted by  $\mathcal O(X_{2\infty})$ and compare it with both the orbifold theory of $(X,D=D_1+D_2)$ and the twisted theory of $(P_{12},X_{1\infty}+X_{2\infty})$ by $\mathcal O(X_{1\infty})\oplus \mathcal O(X_{2\infty})$.  

We first compare this intermediate theory with the twisted theory of $(P_{12},X_{1\infty}+X_{2\infty})$ by $\mathcal O(X_{1\infty})\oplus \mathcal O(X_{2\infty})$. The line bundle $\mathcal O(X_{2\infty})$ defines a hypersurface of $(P_2,X_{2\infty }+D_1)$ which is $(X,D_1+D_2)$. We have the $I$-function of  the twisted theory of $(P_2,X_{2\infty }+D_1)$ by $\mathcal O(X_{2\infty})$ (and restricted to $(X,D_1+D_2)$): 
\begin{align*}
&\sum I^{\on{tw},2}_{(P_2,X_{2\infty })}(\tau_1,\beta)\frac{\prod_{a\leq D_1\cdot\beta}(D_1+\lambda_1+az)}{\prod_{a\leq 0}(D_1+\lambda_1+az)}\prod_{\text{if } D_1\cdot\beta>0}\frac{1}{D_1+\lambda_1+D_1\cdot\beta z}q^\beta\\
=&\sum J_{X,\beta} (\tau_1,\beta)\prod_{i=1,2}\frac{\prod_{a\leq D_i\cdot\beta}(D_i+\lambda_i+az)}{\prod_{a\leq 0}(D_i+\lambda_i+az)}\prod_{\text{if } D_i\cdot\beta>0}\frac{1}{D_i+\lambda_i+D_i\cdot\beta z} q^\beta,
\end{align*}
where we first consider the theory $(P_2,X_{2\infty })$ twisted by $\mathcal O(X_{2\infty})$, then add the root construction along the pullback of $D_1$ (so the bundle $\mathcal O(X_{2\infty})$ is the base variety before taking roots); $\lambda_i$'s are equivariant parameters; $\tau_1$ is the mirror map in $D_1$ and the $I$-functions of these two theories differ by this mirror map.

Now we consider the relation between the orbifold theory of $(X,D_1+D_2)$ and the twisted theory of  $(P_2,X_{2\infty }+D_1)$ by $\mathcal O(X_{2\infty})$. We consider $X_{D_1,r_1}$ as the base space, then we add a root construction along $D_2$ and compare it with the theory of $(P_2,X_{2\infty}+D_1)\rightarrow X_{D_1,r_1}$ twisted by $\mathcal O(X_{2\infty})$. This is then the rank $1$ case with an orbifold base. We can consider the degeneration to the normal cone of $D_2$. Then we compare the following two theories
\[
(Y_{2, (D_1,r_1)}, D_{20}+D_{2\infty})
\]
and\[
(P_{Y_2},D_{20}+X_{2\infty})_{D_1,r_1}, \text{ twisted by } \mathcal O(X_{2\infty}). 
\]
Then, the local model $(P_{Y_2},D_{20}+X_{2\infty})_{D_1,r_1}$ (considering relative divisors as orbifold divisors with large roots) is a toric stack bundle over $Y_{2, (D_1,r_1)}$. We do not get the $I$-function for this toric stack bundle directly from \cite{JTY}. But we can first consider the toric stack bundle over $Y_2$ without rooting along $D_1$. The relative $I$-function for this toric stack bundle is known from \cite{JTY}. Then we take the root construction along (the pullback of) $D_1$. Then we have the $I$-function for the toric stack bundle over $Y_{2, (D_1,r_1)}$ and the $I$-function for the twisted theory. 
Similarly, we have the $I$-function for $(Y_{2, (D_1,r_1)}, D_{20}+D_{2\infty})$. As the divisor $D_1$ is pulled back from $Y_2$, the $I$-function is corrected by a mirror map in the $J$-function of $Y_2$.
When comparing the $I$-function for $(Y_{2, (D_1,r_1)}, D_{20}+D_{2\infty})$ and $(P_{Y_2},D_{20}+X_{2\infty})_{D_1,r_1}, \text{ twisted by } \mathcal O(X_{2\infty})$ , two theories differ by the mirror map of $(Y_2,D_{20})$. 

\begin{remark}
The discussion above also gives the $I$-function of a toric stack bundle when the base is not a smooth projective variety, but a root stack over a smooth projective variety.
\end{remark}

\section{Relative local models}\label{sec:rel-local}

\subsection{Mirror maps for a rank $2$ relative local model}\label{sec:rank2-rel-local}

We consider the following example, which is a relative local model of the general setting. Let $X$ be a smooth projective variety. Let $D_1+D_2$ be an snc divisor of $X$ and $D_{12}:=D_1\cap D_2$.  
We assume that $-K_X$ is nef.  Let $$Y_{1,D_{12}}:=\mathbb P(\mathcal O_{D_{12}}\oplus \mathcal O_{D_{12}}(D_1))\rightarrow D_{12}$$ be a $\mathbb P^1$-bundle over $D_{12}$. We consider an iterative $\mathbb P^1$-bundle $Y_{12}$ over $D_{12}$:
\[
Y_{12}:=\mathbb P(\mathcal O_{Y_{1,D_{12}}}\oplus \mathcal O_{Y_{1,D_{12}}}(D_2))\rightarrow Y_{1,D_{12}}\rightarrow D_{12},
\]
where $\mathcal O_{Y_{1,D_{12}}}(D_2)$ is the pullback of $\mathcal O_{D_{12}}(D_2)$ under the bundle map and $\mathcal O_{D_{12}}(D_2)$  is the restriction of $\mathcal O_X(D_2)$. Equivalently, $Y_{12}$ is the fiber product
\[
Y_{12}:=Y_{1,D_{12}}\times_{D_{12}} Y_{2,D_{12}},
\]
where $Y_{2,D_{12}}:=\mathbb P(\mathcal O_{D_{12}}\oplus \mathcal O_{D_{12}}(D_2))$. Let $D_{i0}$ and $D_{i\infty}$ be the zero and infinity divisors of $Y_{i,D_{12}}$. We also use $D_{i0}$ and $D_{i\infty}$ to denote their pullbacks to $Y_{12}$. 

The bundle $Y_{12}$ appears when we first consider the degeneration of $X$ to the normal cone of $D_1$: $X\leadsto X\cup_{D_1} Y_1$, then consider the degeneration of $Y_1$ to the normal cone of $D_2\subset Y_1$: $Y_1\leadsto Y_1\cup_{D_2}Y_{12}$. Or reversing the order of $D_{1}$ and $D_{2}$. Here $D_2$ also degenerates under the first degeneration and we denote the component in $Y_1$ also by $D_2$.

We consider the relative mirror map for the pair $(Y_{12},D_{10}+D_{20})$, where the invariants are limits of the orbifold invariants of the root stacks associated with the pair $(Y_{12},D_{10}+D_{20})$. Following \cite{FTY} and \cite{TY20b}, root stacks associated with the pair $(Y_{12},D_{10}+D_{20})$ are toric stack bundles over $D_{12}$. By \cite{JTY}, the $I$-function $I_{(Y_{12},D_{10}+D_{20})}(y,y_1,y_2,z)$ of $(Y_{12},D_{10}+D_{20})$ (after taking the large $\vec r$-limit of the $I$-function of the toric stack bundles as in \cite{FTY} and \cite{TY20b}) is
\begin{equation}\label{I-func-P-12}
\begin{split}
   e^{(\sum_{i=1,2}h_{i}\log y_{i})/z}\sum_{\beta\in \on{NE}(D_{12})}\sum_{k_i\in \mathbb Z} & J_{D_{12}, \beta}(z)y^{\beta}y_{1}^{k_1}y_2^{k_2}[1]_{(-k_1+D_1\cdot\beta,-k_2+D_2\cdot\beta)}\\
 & \cdot\prod_{i=1,2}\left(\frac{\prod_{a\leq 0}(h_{i}+az)}{\prod_{a\leq k_i}(h_{i}+az)}\right)\cdot\prod_{\text{if }k_i-D_i\cdot\beta>0}\frac{1}{h_{i}-D_i+(k_i-D_i\cdot\beta)z}.
\end{split}
\end{equation}

Note that if $k_i\neq D_i\cdot\beta$, the $I$-function lies in $H^*(D_{i0})$, we need to have $k_i\geq 0$. Otherwise, the hypergeometric factor $$\frac{\prod_{a\leq 0}(h_{i}+az)}{\prod_{a\leq k_i}(h_{i}+az)}=\prod_{k_i< a\leq 0}(h_i+az)$$ contributes a factor of $h_i$ that vanishes in $H^*(D_{i0})$. So we need to have $k_i\geq 0$ and the hypergeometric factor becomes
\[
\frac{\prod_{a\leq 0}(h_{i}+az)}{\prod_{a\leq k_i}(h_{i}+az)}=\frac{1}{\prod_{0<a\leq k_i}(h_i+az)}=\frac{1}{z^{k_i}\prod_{0<a\leq k_i}(\frac{h_i}{z}+a)}.
\]
This hypergeometric factor contributes negative powers of $z$. Hence, the summands with both $k_1\neq D_1\cdot\beta$ and $k_2\neq D_2\cdot\beta$ do not contribute to  the $z^{\geq 0}$-coefficient of the $I$-function (\ref{I-func-P-12}). We still have the following cases.

\begin{itemize}
\item Suppose $k_1=D_1\cdot\beta$ and $k_2=D_2\cdot\beta$, then we have non-negative powers of $z$ when either $D_1\cdot\beta<0$ or $D_2\cdot\beta<0$. But the summands with $k_1=D_1\cdot\beta<0$ and $k_2=D_2\cdot\beta<0$ do not contribute to the relative mirror map because we assume that $-K_X$ is nef. 
\item Suppose $k_1=D_1\cdot\beta$ and $k_2\neq D_2\cdot\beta$, then we have $k_2\geq 0$. To contribute to the $z^{\geq 0}$-coefficient of the $I$-function, we at least need to have $k_1=D_1\cdot\beta<0$ and $0\leq k_2< D_2\cdot\beta$. 
\item Similarly, for the summands with $k_2=D_2\cdot\beta$ and $0\leq k_1< D_1\cdot\beta$. 
\end{itemize}
Note that the relative mirror map takes values either in $h_1\cup \mathfrak H_{(Y_{1,D_{12}},D_{20})}$ or in $h_2\cup \mathfrak H_{(Y_{2,D_{12}},D_{10})}$.

The relative mirror map is the coefficient of $z^{\geq 0}$ in the $I$-function: 
\begin{equation}\label{mirror-map-P-12}
\begin{split}
\tau_{12}:=&\sum_{i=1,2}h_{i}\log y_{i}\\
&+\sum_{k_1=D_1\cdot\beta<0, 0\leq k_2\leq D_2\cdot\beta} \left[ I_{(Y_{12},D_{10}+D_{20})}(y,y_1,y_2,z) -z\right]_{z^{\geq 0}}\\
&+\sum_{k_2=D_2\cdot\beta<0, 0\leq k_1\leq D_1\cdot\beta} \left[ I_{(Y_{12},D_{10}+D_{20})}(y,y_1,y_2,z) -z\right]_{z^{\geq 0}},
\end{split}
\end{equation}
where the second line takes value in $h_1\cup \mathfrak H_{(Y_{1,D_{12}},D_{20})}$ and the third line takes value in $h_2\cup \mathfrak H_{(Y_{2,D_{12}},D_{10})}$. Note that no terms with both $D_1\cdot\beta<0$ and $D_2\cdot\beta<0$ contribute to the relative mirror map.

Let
\[
\tau_1:=h_{1}\log y_{1}+\sum_{k_1=D_1\cdot\beta<0, 0\leq k_2\leq D_2\cdot\beta} \left[ I_{(Y_{12},D_{10}+D_{20})}(y,y_1,y_2,z) -z\right]_{z^{\geq 0}}\in h_1\cup \mathfrak H_{(Y_{1,D_{12}},D_{20})}
\]
and
\[
\tau_2:=h_{2}\log y_{2}+\sum_{k_2=D_2\cdot\beta<0, 0\leq k_1\leq D_1\cdot\beta} \left[ I_{(Y_{12},D_{10}+D_{20})}(y,y_1,y_2,z) -z\right]_{z^{\geq 0}}\in h_2\cup \mathfrak H_{(Y_{2,D_{12}},D_{10})}.
\]
Then we can write
\[
\tau_{12}=\tau_1+\tau_2.
\]

We now compute the following invariants
\[
\sum_{\beta\in \NE(D_{12})}\langle [\on{pt}]_{(1,0)}\rangle_{0,1,\beta+(D_1\cdot\beta+1)f_1+(D_2\cdot\beta)f_2}^{(Y_{12},D_{10}+D_{20})}q^{\beta}q_1^{D_1\cdot\beta}q_2^{D_2\cdot\beta}.
\]
 via the relative mirror theorem. We extract the $z^{-1}$-coefficient of the relative $J$-function that takes values in $[1]_{(-1,0)}$. This gives
\[
\sum_{\beta\in \NE(D_{12})}\langle [\on{pt}]_{(1,0)}\rangle_{0,1,\beta+(D_1\cdot\beta+1)f_1+(D_2\cdot\beta)f_2}^{(Y_{12},D_{10}+D_{20})}q^{\beta}q_1^{D_1\cdot\beta+1}q_2^{D_2\cdot\beta}.
\]
Now we consider the corresponding coefficient of the relative $I$-function (\ref{I-func-P-12}). By direct computation, the coefficient is just
\[
y_1.
\]

Therefore, we have
\[
\sum_{\beta\in \NE(D_{12})}\langle [\on{pt}]_{(1,0)}\rangle_{0,1,\beta+(D_1\cdot\beta+1)f_1+(D_2\cdot\beta)f_2}^{(Y_{12},D_{10}+D_{20})}q^{\beta}q_1^{D_1\cdot\beta}q_2^{D_2\cdot\beta}
=y_1/q_1,
\]
via the relative mirror map (\ref{mirror-map-P-12}).

\subsection{The Birkhoff factorization procedure}\label{sec:birkhoff}

We now explain how to use the extended $I$-function to compute invariants of the relative-local model with more than one relative marking. For simplicity, we consider the following invariants in the rank $1$ case
\[
\sum_{\beta\in \NE(D),l\geq 0}\frac{1}{l!}\langle [\eta]_{1},[\gamma]_{k},\tau,\ldots,\tau\rangle_{0,l+2,\beta+(D\cdot\beta+k+1)f}^{(Y,D_{0})}q^{\beta}q_{0}^{k},
\]
where $Y=\mathbb P(\mathcal O_D \oplus N_{D/X})$, $D_0$ is the zero divisor of $Y$ and $\tau$ is the mirror map of the non-extended $I$-function for $(Y,D_{0})$.

We first consider the following $I$-function of the pair $(Y,D_{0})$ with $t=\eta t_{\eta}\in H^*(D)$ in the $J$-function of $D$. In other words, we consider the $I$-function $I_{(Y,D_0)}(t_{\eta},y,z)$:
\begin{equation*}
\begin{split}
   e^{(h\log y)/z}\sum_{\beta\in \on{NE}(D)}\sum_{k\in \mathbb Z} & J_{D, \beta}(\eta t_{\eta},z)y^{\beta}y_0^{k}[1]_{-k}\\
& \cdot\left(\frac{\prod_{a\leq 0}(h+az)}{\prod_{a\leq k}(h+az)}\right)\cdot\prod_{\text{if }k>D\cdot\beta}\frac{1}{h-D+(k-D\cdot\beta)z}.
\end{split}
\end{equation*}
Then the $I$-function is of the following form
\[
I_{(Y,D_0)}(t_{\eta},y,z)=z+ \tau+\eta t_{\eta}+  C_1(z)t_\eta+ O(t_\eta^2)+O(z^{-1})\in \mathcal L_{(Y,D_0)},
\]
where $C_1(z)\in \mathfrak H_{(Y,D_0)}[z]$ and $\tau$ is the mirror map when $t_\eta=0$.

Then, by the properties of the Lagrangian cone \cite{Givental04}, we have 
\[
zt_\eta\frac{\partial}{\partial t_{\eta}}I_{(Y,D_0)}(t_{\eta},y,z)=z\eta t_{\eta} +z C_1(z) t_{\eta}+O(t_\eta^2)+O(z^{-1}) \in \mathcal L_{(Y,D_0)}.
\]

Then we consider the extended $I$-function with the extended data $S=\{1\}$. The $S$-extended $I$-function is of the form
\begin{align*}
&I^S_{(Y,D_0)}(t_{\eta},x_1,y,z)\\
=& z+ \tau+\eta t_{\eta}+  C_1(z)t_\eta+x_1[1]_1+t_\eta x_1 [\eta]_1/z+\frac{C_1(z)}{z}\cdot[1]_1 t_\eta x_1 +O(t_\eta^2)+O(z^{-1},x_1) \\
\in& \mathcal L_{(Y,D_0)}.
\end{align*}
Then
\begin{align*}
&zt_\eta\frac{\partial}{\partial t_{\eta}} I^S_{(Y,D_0)}(t_{\eta},x_1,y,z)\\
=&z\eta t_{\eta}+zC_1(z)t_\eta+[\eta]_1t_\eta x_1+C_1(z)\cdot[1]_1 t_\eta x_1+O(t_\eta^2)+O(z^{-1},x_1)\\
\in & \mathcal L_{(Y,D_{0})}.
\end{align*}
If $-K_X$ is nef and $\deg(\eta)=2$, then $C_1(z)=0$. 
To compute invariants with insertion $[\eta]_1$, we can consider the following
\begin{align*}
& I_{(Y,D_0)}(y,z)+zt_\eta\frac{\partial}{\partial t_{\eta}} I^S_{(Y,D_0)}(t_{\eta},x_1,y,z)-zt_\eta\frac{\partial}{\partial t_{\eta}}I_{(Y,D_0)}(t_{\eta},y,z)\\
=& z+\tau+ [\eta]_1t_\eta x_1+O(t_\eta^2)+O(z^{-1},x_1)\in \mathcal L_{(Y,D_0)}.
\end{align*}
The mirror map, modulo $t_\eta^2$ and $x_1$, is the mirror map $\tau$ of the original $I$-function.

When $\deg(\eta)>2$, we have $C_1(z)$  lies in $\mathfrak H_{(Y,D_0)}[z]$ with lower cohomology degree than $\deg (\eta)$. We can repeat this process to also eliminate these terms.

This Birkhoff factorization process, though more complicated, applies to the case where we do not assume $-K_X$ is nef and when there is an iterative $\mathbb P^1$-bundle.

\section{An enumerative meaning of the mirror map}\label{sec:mirror-map-rel}

\subsection{Mirror maps associated with smooth divisors}\label{sec:mirror-map-sm-divisor}

Relative mirror theorems were proved in \cite{FTY} for smooth pairs and in \cite{TY20b} for snc pairs. In both \cite{FTY} and \cite{TY20b}, the irreducible components of the divisors are required to be nef. When $-K_X-D$ is nef, we have a mirror map coming from the $z^0$-coefficient of the $I$-function. We call it the relative mirror map. In \cite{You25}, we have a mirror theorem for snc pairs when the irreducible components of the divisors are not necessarily nef. When $D_i$ is not nef, we may have an additional mirror map that comes from curves mapping into the divisor $D_i$. We call it the mirror map in $D_i$.
The mirror map in $D_i$ is the mirror map for the relative-local model that appears in the degeneration to the normal cone of $D_i$.

For a smooth divisor $D$ which is not nef, we have a relative mirror theorem \cite{You25}:
\begin{align*}
J_{(X,D)}(q,\tau(y),z)&=I_{(X,D)}(y,\tau_D,z)\\
&=\sum_{\beta\in \on{NE}(X)} J_{X, \beta}(\tau_D,z)y^{\beta}\frac{\prod_{a\leq  D\cdot\beta}(D+az)}{\prod_{a\leq 0}(D+az)}\prod_{\text{if } D\cdot\beta>0}\frac{1}{D+D\cdot\beta z}[1]_{ -D\cdot\beta}.
\end{align*}
We recall that the relative mirror theorem in \cite{You25} was proved via degeneration to the normal cone of $D$ in $X$. Let $$Y:=\mathbb P( \mathcal O_{D}\oplus L), \text{ with } L:=N_{D/X}$$ and $$D_{0}:=\mathbb P_{D}(N_{D/X})\subset Y$$ be the zero divisor of $Y$. Let $h=c_1(\mathcal O_{Y}(1))$. The mirror map $\tau_D$ in $D$ refers to the mirror map between the relative $J$-function and the relative $I$-function $I_{(Y,D_{0})}(y,z)$ of the pair $(Y,D_{0})$: 

\begin{equation}\label{I-func-P-D-0}
\begin{split}
   e^{h_{0}\log y_{0}/z}\sum_{\beta\in \on{NE}(D)}\sum_{k\in \mathbb Z} & J_{D, \beta}(\tau_{0.2},z)y^{\beta}y_{0}^k[1]_{-k+c_1(N_{D/X})\cdot\beta}
\cdot\left(\frac{\prod_{a\leq 0}(h_{0}+az)}{\prod_{a\leq k}(h_{0}+az)}\right)\\
&\cdot\prod_{k>c_1(N_{D/X})\cdot\beta}\frac{1}{h_{0}-c_1(N_{D/X})+(k-c_1(N_{D/X})\cdot\beta)z},
\end{split}
\end{equation}
where $h_{0}:=c_1(\mathcal O_{Y}(1))$, $\tau_{0,2}=\sum p_j\log y_j\in H^2(D)$ and $\{p_j\}$ is an integral, nef basis of $H^2(D)$.

\begin{remark}
 If we consider the degeneration of $X$ to the normal cone of $D$, then the absolute invariants of $X$ are computed by the relative invariants of $(X,D)$ and the relative invariants of $(Y,D_0)$. The relative mirror theorem of \cite{FTY} and \cite{You25} expresses the $I$-function of $(X,D)$ in terms of the $J$-function of $X$. Therefore, it is natural to expect that the relative invariants of $(Y,D_0)$ may play some roles in the relative mirror theorem and these relative invariants of $(Y,D_0)$ are the inverses of the mirror maps that appear in the $J$-function of $X$. 
\end{remark}

 We now assume that the anticanonical class of $X$ is nef. When $k\neq c_1(N_{D/X})\cdot\beta$, the $I$-function of $(Y,D_0)$ takes values in $H^*(D_0)$. If $k<0$, then
 \[
 \frac{\prod_{a\leq 0}(h_{0}+az)}{\prod_{a\leq k}(h_{0}+az)}=\prod_{k<a\leq 0}(h_{0}+az).
 \]
 Hence, this hypergeometric factor has a factor $h_{0}$ that is zero in $H^*(D_0)$. So, the terms with $0>k\neq c_1(N_{D/X})\cdot\beta$ in the $I$-function (\ref{I-func-P-D-0}) do not contribute to the mirror map. 
 The mirror map is the $z^0$-coefficient of the $I$-function. The $z^0$-coefficient appears only when 
\[
k=c_1(N_{D/X})\cdot\beta, \, c_1(N_{D/X})\cdot\beta<0 \text{ and } (-K_D+c_1(N_{D/X}))\cdot \beta=0.
\]

We can compute the $z^0$-coefficient of the $I$-function (\ref{I-func-P-D-0}), then the mirror map is
\begin{align*}
& h_{0}\log q_{0}+\sum p_j\log q_j\\
=& h_{0}\log y_{0}+\sum p_j\log y_j\\
&+\sum_{\substack{\beta \in \on{NE}(D)\\ d:=K_{D}\cdot\beta=c_1(N_{D/X})\cdot\beta\leq -2 }} \langle [\on{pt}]\psi^{-d-2}\rangle_{0,1,\beta}^{D} (-1)^{-d-1}(-d-1)!y^\beta y_0^{d}(h_{0}).
\end{align*}
Suppose that we have an snc divisor $D_1+D_2\cdots+D_m\subset X$. For each $D_i$, we have such a mirror map which can be written as
\[
\log q_{i0}=\log y_{i0}+\sum_{\substack{\beta \in \on{NE}(D_i)\\ d_i:=K_{D_i}\cdot\beta=c_1(N_{D_i/X})\cdot\beta\leq -2 }} \langle [\on{pt}]\psi^{-d_i-2}\rangle_{0,1,\beta}^{D_i}(-1)^{-d_i-1} (-d_i-1)!y^\beta y_{i0}^{d}.
\]
We can write it as follows:
\begin{align}\label{mirror-map-q-y}
q_{i0}=\exp\left(\sum_{\substack{\beta \in \on{NE}(D_i)\\ d_i=K_{D_i}\cdot\beta=c_1(N_{D_i/X})\cdot\beta\leq -2 }} y^\beta y_{i0}^{d} \langle [\on{pt}]\psi^{-d_i-2}\rangle_{0,1,\beta}^{D_i} (-1)^{-d_i-1}(-d_i-1)!\right)y_{i0}.
\end{align}

\subsection{An enumerative meaning of the mirror map}\label{sec:enumerative-meaning}

For an snc divisor $D=D_1+\cdots+D_m$, we consider mirror maps associated with an irreducible component $D_i$ of $D$.

Let $\tau_{D_i}$ be the mirror map between the $J$-function of $(Y_i,D_{i0})$, where $Y_i:=\mathbb P(\mathcal O_{D_i}\oplus N_{D_i/ X})$ and $D_{i0}$ is the zero divisor of $Y_i$, and the $I$-function of $(Y_i,D_{i0})$. 

We assume that $-K_X$ is nef, we consider
\begin{align}\label{mirror-map-D-i}
\tau_{D_i}:=\sum_{\substack{\beta\in \NE(D_i):d_i:=K_{D_i}\cdot\beta\leq -2\\-K_{D_i}\cdot\beta=-c_1(N_{D_i/X})\cdot\beta}}\langle [\on{pt}]\psi^{-d_i-2}\rangle_{0,1,\beta}^{D_i}(-1)^{-d_i-1}(-d_i-1)!y^\beta y_{i0}^{d_i}h_{i0}.
\end{align}

As in \cite{You25} and \cite{You25b}, we can consider the class $\tau_{D_i}$ as taking value in $H^*(X)$. For the curve class $\beta\in \NE(D_i)$, we consider it as a curve class in $X$ by $\iota_*\beta\in \NE(X)$, where $\iota: D_i\hookrightarrow X$ is the inclusion map.  If we do not assume $-K_X$ is nef, $\tau_{D_i}$ may contain non-zero coefficients of positive powers of $z$.

Now we give an enumerative meaning of the mirror maps for varieties with nef anticanonical class in terms of the relative Gromov--Witten invariants of $(Y_i,D_{i0})$. We consider the following generating function of one-point relative invariants of $(Y_i,D_{i0}):$
\begin{align}\label{1-pt-rel-inv}
1+\delta_i^{\on{rel}}(q):=1+\sum_{\beta\in \NE(D_i), c_1(N_{D_i/X})\cdot\beta\leq -2}\langle [\on{pt}]_1\rangle_{0,1,\beta+(D_i\cdot\beta+1)f_i}^{(Y_i,D_{i0})}q^\beta q_{i0}^{c_1(N_{D_i/X})\cdot\beta},
\end{align}
where $f_i$ is the class of a fiber of the bundle $Y_i$.
We can consider the invariants in (\ref{1-pt-rel-inv}) as counting disks in the complement $Y_i\setminus D_{i0}$ which is $N_{D_i}$. We have the following.
\begin{theorem}\label{thm-enumerative-meaning-rel}
Let $X$ be a smooth projective variety with nef anticanonical class. The following identity gives an enumerative meaning of the mirror map in $D_i$ in terms of relative invariants of $(Y_i,D_{i0})$:
\begin{align*}
    1+\delta_i^{\on{rel}}(q)
    =\exp\left(-\sum_{\substack{\beta\in \NE(D_i):\\d_i:=K_{D_i}\cdot\beta=c_1(N_{D_i/X})\cdot\beta\leq -2}} y^\beta y_{i0}^{d_i}\langle [\on{pt}]\psi^{-d_i-2}\rangle_{0,1,\beta}^{D_i} (-1)^{-d_i-1}(-d_i-1)!\right),
\end{align*}
where $q$ and $y$ are related via the change of variables (\ref{mirror-map-q-y}).
\end{theorem}

\begin{proof}
We compute these invariants from the relative mirror theorem using the relative $I$-function (\ref{I-func-P-D-0}). Recall that the small ambient $J$-function of $(Y_i,D_{i0})$ is
\[
z+\sum_{\beta\in NE(D_i)\setminus \{0\},[\gamma]}q^\beta q_i^k\left\langle \frac{[\gamma]_{k-c_1(N_{D_i/X})\cdot\beta}}{z-\bar{\psi}}\right\rangle_{0,l,\beta+kf_i}^{(Y_i,D_{i0})}[\gamma^\vee]_{-k+c_1(N_{D_i/X})\cdot\beta},
\]
where we sum over $[\gamma]\in \iota^*H^*(Y_i)\subset \mathfrak H$, which are pulled back from $H^*(Y_i)$ via the inclusion map $\iota:D_{i0}\hookrightarrow Y_i$.

We consider the $z^{-1}$-coefficient of the $J$-function of $(Y_i,D_{i0})$ that takes values in $\mathfrak H_{< 0}^0=H^0(D_{i0})$ (which implies $k>c_1(N_{D_i/X})\cdot\beta$). Then there cannot be descendant classes and the unique marking has the insertion $[\on{pt}]\in H^*(D_{i0})$. Furthermore, by the virtual dimension constraint, we have
\[
\dim_{\mathbb C}Y_i-3+(-K_{D_i}\cdot\beta)+kh_i\cdot f_i+1=\dim_{\mathbb C}Y_i-1.
\]
So, we need to have 
\[
-K_{D_i}\cdot\beta+k-1=0.
\]
We also have
\[
-K_{D_i}\cdot\beta+k>-K_{D_i}\cdot\beta+c_1(N_{D_i/X})\cdot\beta\geq 0.
\]
Hence, we have
\[
(-K_{D_i}+c_1(N_{D_i/X}))\cdot\beta=0 \text{ and } k=c_1(N_{D_i/X})\cdot\beta+1.
\]
Therefore, the  $z^{-1}$-coefficient of the $J$-function of $(Y_i,D_{i0})$ that takes value in $H^0(D_{i0})$ is:
\[
q_i+\sum_{\beta\in \NE(D_i)\setminus \{0\}}\langle [\on{pt}]_1\rangle_{0,1,\beta+(D_i\cdot\beta+1)f_i}^{(Y_i,D_{i0})}q^\beta q_i^{c_1(N_{D_i/X})\cdot\beta+1},
\]
where $\beta$ satisfies $(-K_{D_i}+c_1(N_{D_i/ X}))\cdot\beta=0$.

Now we compute the corresponding coefficient of the $I$-function:
\begin{equation*}
\begin{split}
   e^{h_{i0}\log y_{i0}/z}\sum_{\beta\in \on{NE}(D_i)}\sum_{k\in \mathbb Z} & J_{D_i, \beta}(\tau_{0.2},z)y^{\beta}y_{i0}^k[1]_{-k+c_1(N_{D_i/X})\cdot\beta}
\cdot\left(\frac{\prod_{a\leq 0}(h_{i0}+az)}{\prod_{a\leq k}(h_{i0}+az)}\right)\\
&\cdot\prod_{k>c_1(N_{D_i/X})\cdot\beta}\frac{1}{h_{i0}-c_1(N_{D_i/X})+(k-c_1(N_{D_i/X})\cdot\beta)z}.
\end{split}
\end{equation*}
Recall that the $J$-function of $D_i$ is
\[
J_{D_i,\beta}(y,z)=e^{\sum_{j=1}^r p_j\log y_j/z}\left(z+\sum_{ \beta\in \NE(D_i)\setminus \{0\},\alpha,a}y^{\beta}\left\langle \phi_\alpha{\psi}^a\right\rangle_{0,1, \beta}^{D_i}\phi^{\alpha}\right)\frac{1}{z^{a+1}},
\]
where $a=\dim_{\mathbb C}D_i-3+(-K_{D_i}\cdot\beta)-\frac{1}{2}\deg(\phi_\alpha)$. Suppose $\beta\neq 0$. For the $z^{-1}$-coefficient of the $I$-function of $(Y_i,D_{i0})$ that takes value in $H^0(D_{i0})$, we need to have  $k\geq 0$. Otherwise, the numerator of the $I$-function will have a factor of $h_{i0}$ that is zero in $H^*(D_{i0})$. Therefore, we can write the factor
\begin{align*}
\frac{\prod_{a\leq 0}(h_{i0}+az)}{\prod_{a\leq k}(h_{i0}+az)}
=\frac{1}{z^{k}\prod_{a\leq k}(h_{i0}/z+a)}.
\end{align*}
As $k>0$, the $z^{-1}$-coefficient of the $I$-function is zero when $\beta \neq 0$. 
Therefore, we need to have $\beta=0$, that is, the contribution from the $J$-function of $D_i$ is just the term $z$. We also need to have $k=1$. Therefore, the  $z^{-1}$-coefficient of the $I$-function of $(Y_i,D_{i0})$ that takes value in $\mathfrak H_{< 0}^0=H^0(D_{i0})$ is
\[
y_i.
\]
Therefore, by the mirror theorem, we have
\[
q_i+\sum_{\beta\in \NE(D_i)}\langle [\on{pt}]_1\rangle_{0,1,\beta+(D_i\cdot\beta+1)f_i}^{(Y_i,D_{i0})}q^\beta q_i^{c_1(N_{D_i/X})\cdot\beta+1}=y_i.
\]
Hence 
\begin{align*}
    &1+\sum_{\beta\in \NE(D_i)}\langle [\on{pt}]_1\rangle_{0,1,\beta+(D_i\cdot\beta+1)f_i}^{(Y_i,D_{i0})}q^\beta q_i^{c_1(N_{D_i/X})\cdot\beta}\\
    =& y_i/q_i\\
    =& \exp\left(-\sum_{\substack{\beta\in \NE(D_i)\\d_i:=K_{D_i}\cdot\beta=c_1(N_{D_i/X})\cdot\beta\leq -2}} y^\beta y_0^{d_i}\langle [\on{pt}]\psi^{-d_i-2}\rangle_{0,1,\beta}^{D_i} (-1)^{-d_i-1}(-d_i-1)!\right),
\end{align*}
where the second line follows from (\ref{mirror-map-q-y}).
Therefore, the generating function (\ref{1-pt-rel-inv}) is the inverse of the mirror map in $D_i$. This provides an enumerative meaning of the mirror map in $D_i$.

\end{proof}

\section{Relative mirror theorem}

%\subsection{The relative $I$-function}

 Following \cite{You25}, 
the $I$-function $I_{(X,D)}(y,\tau,z)$ for $(X,D)$ is of the form
\begin{equation}\label{I-func-X-D-amb-0}
\begin{split}
\sum_{\beta\in \on{NE}(X)} J_{X, \beta}(\tau_D,z)  y^{\beta}\left(\prod_{i=1}^m\frac{\prod_{ a\leq D_i\cdot\beta}(D_i+az)}{\prod_{ a\leq 0}(D_i+az)}\right)
\cdot\prod_{i:D_i\cdot\beta>0}\frac{1}{D_i+D_i\cdot\beta z}[1]_{ -D\cdot\beta}.
\end{split}
\end{equation}
We focus on the case where $D$ is an snc anticanonical divisor of $X$. We further assume that $-K_X$ is nef. The $I$-function is equal to the $J$-function of $(X,D)$ via the relative mirror map.

In Section \ref{sec:mirror-map-sm-divisor}, we computed the mirror maps associated with a smooth divisor. In Section \ref{sec:enumerative-meaning}, we provide an enumerative meaning of this mirror map in terms of relative invariants.

We can think of the mirror map (\ref{mirror-map-D-i}) as taking values in $H^*(X)$ because we can think of the divisor class $h_{i0}$ as coming from the divisor class $D_i$ under the degeneration to the normal cone of $D_i$. For the curve class $\beta\in \NE(D_i)$, we consider it as a curve class in $X$ by $\iota_*\beta\in \NE(X)$. By abuse of notation, we still denote it by $\beta$.  We write the mirror map (\ref{mirror-map-D-i}) as
\begin{align}
\tau_{D_i}:=\sum_{\substack{\beta\in \NE(D_i):d_i:=-K_{D_i}\cdot\beta\geq 2\\-K_{D_i}\cdot\beta=-c_1(N_{D_i/X})\cdot\beta}}\langle [\on{pt}]\psi^{d_i-2}\rangle_{0,1,\beta}^{D_i}(-1)^{d_i-1}(d_i-1)!y^\beta y_i^{d_i}D_{i}.
\end{align}
We write the mirror map in $D=D_1+\cdot+D_m$ as 
\[
\tau_{D}=\sum_{i=1}^m \tau_{D_i}.
\]
We also have the following.
\begin{lemma}\label{lemma-J-tau}
   Let $X$ be a smooth projective variety with $-K_X$ nef. When $D_i\cdot\beta<0$, the part of the $J$-function $J_{X,\beta}(\tau_D,z)$ takes value in $D_i\cup H^*(X)$.
\end{lemma}  
\begin{proof}

  The argument is similar to \cite{You25b}*{Lemma 3.2}. We consider the degeneration of $X$ to the normal cone of $D_i$ and apply the degeneration formula to the invariants in $J_{X,\beta}(\tau_{D_i},z)$. As in \cite{You25b}*{Lemma 3.2}, we can assume that the distinguished marking is away from $D_i$. Here we do not assume that $D_i$ is anticanonical. But the proof is similar. In particular, we need to compute the invariants of the following form
\[
\sum_{\beta, l\geq 0}\langle \eta, \tau, \ldots,\tau\rangle_{0,l+1,\beta}^{(Y_i,D_{i0})},
\]
where $\tau$ is the mirror map for $(Y_i,D_{i0})$. When $\eta=[\gamma]_d$ for $\gamma\in H^*(D_i)$ and $d>0$, then the invariants form the $z^{-1}$-coefficient of the relative $I$-function that takes value in $[\gamma^\vee]_{-d}$. The relative $I$-function is
\begin{equation}\label{I-func-P-D-0-i}
\begin{split}
   e^{h_{i0}\log y_{i0}/z}\sum_{\beta\in \on{NE}(D_i)}\sum_{k\in \mathbb Z} & J_{D_i, \beta}(\tau_{0.2},z)y^{\beta}y_{i0}^k[1]_{-k+c_1(N_{D_i/X})\cdot\beta}
\cdot\left(\frac{\prod_{a\leq 0}(h_{0i}+az)}{\prod_{a\leq k}(h_{i0}+az)}\right)\\
&\cdot\prod_{k>c_1(N_{D_i/X})\cdot\beta}\frac{1}{h_{i0}-c_1(N_{D_i/X})+(k-c_1(N_{D_i/X})\cdot\beta)z},
\end{split}
\end{equation}
When $d=k+c_1(N_{D_i/X})\cdot\beta>0$, we will also have $k\geq 0$. From the expression of the $J$-function $J_{D_i, \beta}$, we see that the $z^{-1}$-coefficient of the relative $I$-function that takes value in $[\gamma^\vee]_{-d}$ is zero unless the curve class is the class of a fiber.

When we have more than one element in the cohomology weighted partition $\eta$, that is, we have several relative markings, we can compute these invariants with some extra markings through the Birkhoff factorization procedure explained in Section \ref{sec:birkhoff}. These invariants are also zero, unless the curve class is the class of a fiber. Then, all the curve classes are distributed to the vertex $v_0$ on the $X$-side with the distinguished marking attached. Then we have $D_i\cdot\beta>0$, which contradicts the assumption that $D_i\cdot\beta<0$. 

As in \cite{You25b}*{Lemma 3.2}, this implies that the $J$-function $J_{X,\beta}(\tau_{D_i},z)$ lies in $D_i\cup H^*(X)$ when $D_i\cdot\beta<0$. For $j\neq i$, $\tau_{D_j}$ lies in $H^2(X)$ hence can be added by the divisor equation. We still have the $J$-function $J_{X,\beta}(\tau_D,z)$ lies in $D_i\cup H^*(X)$. 
\end{proof}

Now we take a closer look at the relative $I$-function (\ref{I-func-X-D-amb-0}). If $D_i\cdot\beta<0$, the hypergeometric factor
\[
\frac{\prod_{a\leq D_i\cdot\beta}(D_i+az)}{\prod_{a\leq 0}D_i+az}=\frac{1}{\prod_{D_i\cdot\beta< a\leq 0}D_i+az}.
\]
We have a factor of $D_i$ in the denominator, and this is not well-defined. By Lemma \ref{lemma-J-tau}, then the $J$-function $J_{X,\beta}(\tau_D,z)$ takes value in $D_i\cup H^*(X)$. The expression of the $I$-function (\ref{I-func-X-D-amb-0}) actually means that these factors of $D_i$ are canceled. So, the $I$-function is well-defined. Without the mirror map $\tau_D$, the $I$-function may not be well-defined. 

In other words, we first consider an equivariant $I$-function of a twisted theory of a bundle $(P_m,X_\infty)$ over $X$. The non-equivariant limit may not exist. But by inserting $\tau_D$, we can make sense of the non-equivariant limit.

%\subsection{Relative mirror map in the nef anticanonical case}

When $-K_X$ is nef, the term $\tau_D(y)\in H^2(X)$ in $$J_X(\tau_D(y),z)=z+\tau_D(y)+O(z^{-1})$$ does not contribute to the relative mirror map. This is because of the following. First of all, $\tau_D(y)$ does not depend on $z$. In $\tau_D(y)$, we need to have $D_i\cdot\beta<0$ for some $i$ and $-K_X\cdot\beta=0$. For the hypergeometric modification
\begin{align*}
&\left(\prod_{i=1}^m\frac{\prod_{ a\leq D_i\cdot\beta}(D_i+az)}{\prod_{ a\leq 0}(D_i+az)}\right)
\cdot\prod_{i:D_i\cdot\beta>0}\frac{1}{D_i+D_i\cdot\beta z}\\
=&\prod_{i:D_i\cdot\beta>0}z^{D_i\cdot\beta-1}\prod_{ 0<a\leq D_i\cdot\beta-1}\left(\frac{D_i}{z}+a\right)\prod_{i:D_i\cdot\beta<0}z^{D_i\cdot\beta-1}\frac{1}{\prod_{ D_i\cdot\beta<a\leq 0}(\frac{D_i}{z}+a)},
\end{align*}
which only has negative powers of $z$ because  $D=\sum_{i=1}^m D_i$ is anticanonical and $-K_X\cdot\beta=0$.  Therefore, it does not contribute to the mirror map.

Now we compute the relative mirror map. The $z^0$-coefficient of the relative $I$-function (\ref{I-func-X-D-amb-0}), denoted by $\tau(y)$, is the (non-extended) relative mirror map:
\begin{equation}\label{mirror-map}
\begin{split}
&\sum_{i=1}^{\mathrm r}p_i \log y_i\\
+&\sum_{i=1}^m\sum_{\substack{\beta\in \NE(X) \\ d_i>0,d_j\leq 0, \text{ for } j \neq i}}\left[\sum_{l\geq 0,k\geq 2,\beta^\prime\in\NE(X)}\frac{1}{l!}\langle [\on{pt}]_{D_{\beta^\prime,-}}\psi^{k-2},\tau_D,\ldots,\tau_D\rangle_{0,1+l,\beta^\prime}^X y^{\beta^\prime}\right]_{y^\beta} y^\beta\\
& \qquad \qquad \qquad \qquad \cdot\frac{(d_i-1)!}{\prod_{j: d_j<0}(-1)^{-d_j-1}(-d_j-1)!}[1]_{-\vec d},
\end{split}
\end{equation}
where $d_i:=D_i\cdot\beta$, $D_{\beta,-}=\cap_{i: D_i\cdot\beta<0} D_i$ and $ [\on{pt}]_{D_{\beta,-}}\in H^*(X)$ is the pullback of the point-class in $H^*(D_{\beta,-})$.

Then the $I$-function and the $J$-function are related by the following equality:
\[
J_{(X,D)}(\tau(y),z)=I_{(X,D)}(y,\tau_D,z).
\]
Therefore we can state the relative mirror theorem more precisely for varieties with nef anticanonical class.
\begin{theorem}
Let $X$ be a smooth projective variety with nef anticanonical class and $D\subset X$ be an snc anticanonical divisor. The $I$-function $I_{(X,D)}(y,\tau_D,z)$ for $(X,D)$ is
\begin{equation}\label{I-func-X-D-amb}
\begin{split}
\sum_{\beta\in \on{NE}(X)} J_{X, \beta}(\tau_D,z)  y^{\beta}\left(\prod_{i=1}^m\frac{\prod_{ a\leq D_i\cdot\beta}(D_i+az)}{\prod_{ a\leq 0}(D_i+az)}\right)
\cdot\prod_{i:D_i\cdot\beta>0}\frac{1}{D_i+D_i\cdot\beta z}[1]_{ -D\cdot\beta},
\end{split}
\end{equation}
where $\tau_D:=\sum_{i=1}^m \tau_{D_i}$ and $\tau_{D_i}$'s are mirror maps in $D_i$.
The $I$-function $I_{(X,D)}(y,\tau_D,z)$ is equal to the $J$-function of $(X,D)$ via the relative mirror map (\ref{mirror-map}).
\end{theorem}

Let 
\[
S=\{\vec a_1,\ldots, \vec a_k\},
\]
where $\vec a_i\in (\mathbb Z_{\geq 0})^m$.
We can also consider the extended $I$-function with the extended data $S$.

\begin{corollary}\label{cor-extended-rel-I-func}
Let $X$ be a smooth projective variety with nef anticanonical class and $D\subset X$ be an snc anticanonical divisor. The $S$-extended $I$-function $I_{(X,D)}^S(Q,q,x_{\vec a},\tau_D,z)$ for $(X,D)$ is
\begin{equation}\label{extended-rel-I-func}
\begin{split}
&e^{\sum_{i=1}^m D_i\log q_i/z}\sum_{\beta\in \on{NE}(X)} \sum_{(l_1,\ldots,l_k)\in (\mathbb Z_{\geq 0})^k}\frac{J_{X, \beta}(\tau_D,z)Q^{\beta}q^{D\cdot\beta}\prod_{i=1}^kx_{\vec a_i}^{l_i}}{z^{\sum_{i=1}^k l_i}\prod_{i=1}^k (l_i!)}\\
&\cdot\prod_{j=1}^m\frac{\prod_{ a\leq D_j\cdot\beta}(D_j+az)}{\prod_{ a\leq 0}(D_j+az)}\prod_{j: D_j\cdot\beta-\sum_{i=1}^k l_ia_{ij}>0}\frac{1}{(D_j+(D_j\cdot\beta-\sum_{i=1}^k l_ia_{ij})z)}\\
& \cdot [1]_{ (-D_1\cdot\beta+\sum_{i=1}^k l_ia_{i1},\ldots, -D_m\cdot\beta+\sum_{i=1}^k l_ia_{im})}.
\end{split}
\end{equation}
The $S$-extended $I$-function $I_{(X,D)}^S(Q,q,x_{\vec a},\tau_D,z)$ is equal to the $J$-function of $(X,D)$ via the relative mirror map.
\end{corollary}

\section{Mirror symmetry for semi-Fano toric varieties}

\subsection{Mirror theorems}

Let $X$ be a semi-Fano toric variety. 
Recall that the small $J$-function for the absolute Gromov--Witten theory of $X$ is
\[
J_{X}(q,z)=e^{\sum_{i=1}^{\mathrm r} p_i\log q_i/z}\left(z+\sum_{\substack{(\beta,l)\neq (0,0), (0,1)\\ \beta\in \on{NE(X)}}}\sum_{\alpha}\frac{q^{\beta}}{l!}\left\langle \frac{\phi_\alpha}{z-\psi}\right\rangle_{0,1, \beta}^{X}\phi^{\alpha}\right),
\]
where $\tau_{0,2}=\sum_{i=1}^{\mathrm r} p_i \log q_i\in H^2(X)$; $\{\phi_\alpha\}$ is a basis of $H^*(X)$; $\{\phi^\alpha\}$ is the dual basis under the Poincar\'e pairing.

By \cite{Givental98}, the $I$-function for a toric variety $X$ is

\[
I_{X}(y,z)
= ze^{t/z}\sum_{\beta\in \on{NE}(X)}y^{\beta}\left(\prod_{i=1}^{m}\frac{\prod_{a\leq 0}({D}_i+az)}{\prod_{a \leq D_i\cdot \beta}({D}_i+az)}\right),
\]
where $t=\sum_{a=1}^{\mathrm r}  p_a \log y_a$, $y^\beta=y_1^{p_1\cdot \beta}\cdots y_{\mathrm r}^{p_{\mathrm r}\cdot \beta}$ and ${D}_i$'s are toric divisors.

The $I$-function can be expanded as
\[
z+\sum_{a=1}^{\mathrm r}  p_a \log y_a+\sum_{j}{D}_j\sum_{\substack{c_1(X)\cdot \beta=0,D_j\cdot \beta<0\\ D_i\cdot \beta\geq 0, \forall i\neq j}} \frac{(-1)^{-D_j\cdot\beta-1}(-D_j\cdot \beta-1)!}{\prod_{i=1, i\neq j}^m (D_i\cdot \beta)!}y^\beta+O(z^{-1}).
\]

The $J$-function and the $I$-function are related by the following change of variables, called the (absolute) mirror map:
\begin{align}\label{toric-mirror map}
\sum_{i=1}^{\mathrm r} p_i\log q_i=\sum_{i=1}^{\mathrm r} p_i\log y_i+\sum_{j}{D}_jg_j(y)
\end{align}
where
\[
g_j(y):=\sum_{\substack{c_1(X)\cdot \beta=0,D_j\cdot \beta<0\\ D_i\cdot \beta\geq 0, \forall i\neq j}} \frac{(-1)^{-D_j\cdot\beta-1}(-D_j\cdot \beta-1)!}{\prod_{i=1, i\neq j}^m (D_i\cdot \beta)!}y^\beta.
\]

The $I$-function for a toric pair $(X,D_{i_0})$ can be easily obtained as a limit of the $I$-function of the root stack $X_{D_{i_0},r}$. As $X_{D_{i_0},r}$ is a toric orbifold, we know the $I$-function of it from \cite{CCIT15} and take the $r\rightarrow \infty$ limit, we have:

\begin{align*}
&I_{(X,D_{i_0})}(y,z)\\
=& ze^{t/z}\sum_{\beta\in \on{NE}(X),D_{i_0}\cdot\beta>0}y^{\beta}\left(\prod_{i=1}^{m}\frac{\prod_{a\leq 0}({D}_i+az)}{\prod_{a \leq D_i\cdot \beta}({D}_i+az)}\right)\left(\prod_{0<a< D_{i_0}\cdot \beta }(D_{i_0}+az)\right)[1]_{-D_{i_0}\cdot \beta}\\
&+ze^{t/z}\sum_{\beta\in \on{NE}(X),D_{i_0}\cdot\beta\leq 0}y^{\beta}\left(\prod_{i=1}^{m}\frac{\prod_{a\leq 0}({D}_i+az)}{\prod_{a \leq D_i\cdot \beta}({D}_i+az)}\right)\left(\frac{1}{\prod_{D_{i_0}\cdot\beta<a \leq 0}(D_{i_0}+az)}\right)[1]_{-D_{i_0}\cdot \beta}.
\end{align*}

After cancellation, we can write it as 
\begin{align*}
&I_{(X,D_{i_0})}(y,z)\\
=& ze^{t/z}\sum_{\beta\in \on{NE}(X)}y^{\beta}\left(\prod_{i=1, i\neq i_0}^{m}\frac{\prod_{a\leq 0}({D}_i+az)}{\prod_{a \leq D_i\cdot \beta}({D}_i+az)}\right)\left(\prod_{\text{if }D_{i_0}\cdot\beta>0}\frac{1}{D_{i_0}+(D_{i_0}\cdot\beta)z}\right)[1]_{-D_{i_0}\cdot \beta}.\\
\end{align*}

\subsection{Instanton corrections for semi-Fano toric varieties}

We recall the Hori--Vafa mirror of toric varieties. The LG potential of the Hori-Vafa mirror is
\[
W=\sum_{i=1}^{m} x_i,
\] 
where $x_i$'s satisfy the relation
\[
\prod_{i=1}^m  x_i^{D_i\cdot\beta}=q^{\beta}.
\]

The instanton corrected potential for semi-Fano toric varieties are computed in \cite{CLLT} in terms of disk countings associated with toric divisors $D_i$. We briefly recall it here. The instanton corrected potential is obtained from the Hori-Vafa potential via a change of coordinates
\[
x_i\mapsto \left(1+\delta_i^{\on{open}}(q)\right)x_i,
\]
where $\delta_i^{\on{open}}(q)$ is a generating function of open Gromov--Witten invariants of the toric variety $X$. We briefly describe it here and refer the reader to \cite{CLLT} for more details. The toric variety $X$ admits a Hamiltonian action by the torus $T\cong (\mathbb C^\times)^n$. Let $L\subset X$ be a regular fiber of the associated moment map. Let $\beta_i\in \pi_2(X,L)$be the basic disc class associated with a toric divisor $D_i$ and let $\beta \in H_2(X,\mathbb Z)$ be an effective curve class with $-K_X\cdot\beta=0$. The genus zero open Gromov--Witten invariant $n_1(\beta_i+\beta)$ is a virtual count of holomorphic discs in $X$ bounded by $L$ representing the class $\beta_i+\beta$ defined in \cite{CLLT}*{Definition 2.1}.  The generating function of open Gromov--Witten invariants is
\[
\delta_i^{\on{open}}(q):=\sum_{\beta\in NE(X), -K_X\cdot\beta=0} n_1(\beta_i+\beta)q^\beta.
\]

Furthermore,  in \cite{CLLT}*{Theorem 1.1} it was shown that
\[
1+\delta_i^{\on{open}}(q)=\exp (-g_i(y(q))).
\]

\section{Theta functions in mirror symmetry}

Intrinsic mirror symmetry is a mirror construction in the Gross--Siebert program studied in \cite{GS19} which provides a general, foundational construction of mirror pairs for log Calabi-Yau varieties and degenerations of Calabi-Yau manifolds.. We consider a variant of the intrinsic mirror symmetry construction in \cite{TY20c} using orbifold invariants. Orbifold theta functions of an snc log Calabi--Yau pair are defined as follows.

\begin{definition}[=\cite{You24}, Definition 1.6]\label{def-theta}
For an snc log Calabi--Yau pair $(X,D)$,    the theta functions are defined as follows: Fix $\vec r \in B(\mathbb Z)\setminus \{0\}$. Let $\sigma_{\on{max}}\in \Sigma(X)$ be a maximal cone of $\Sigma(X)$ such that $p\in \sigma_{\on{max}}$, then
    \begin{align*}
   \vartheta_{\vec r}(p)&:=
   \sum_{\vec k\in {\mathbb Z}^m} \sum_{\beta: D_i\cdot \beta=k_i+r_i}N_{\vec r, \vec{\mathbf b}, -\vec{\mathbf{b}}+\vec k}^\beta t^{\beta} x^{-\vec k},
    \end{align*}
where the invariants are three-point genus zero orbifold invariants of $(X,D)$ with contact orders (or ages) $\vec r, \vec{\mathbf b}$ and, $-\vec{\mathbf{b}}+\vec k$ and, the last two markings are mid-age markings along $D_i$ for $i\in I_\sigma$ for $\sigma=\sigma_{\on{max}}$. 
\end{definition}

Recall that we can define theta functions using mirror maps. %The mirror map here refers to the mirror map in $D$.

\begin{definition}\label{def-theta-tau-mirror}
For a smooth projective variety $X$ with nef snc anticanonical divisor $D$, let $\tau\in \mathfrak H$ with $\deg^0(\tau)\leq 1$ be the non-extended mirror map (\ref{mirror-map}).  Theta functions with quantum corrections are defined as follows: Fix $\vec r \in B(\mathbb Z)\setminus \{0\}$. Let $\sigma_{\on{max}}\in \Sigma(X)$ be a maximal cone of $\Sigma(X)$ such that $p\in \sigma_{\on{max}}$, then
    \begin{align}\label{iden-theta-tau}
   \tilde{\vartheta}_{\tau,\vec r}(p)&:=
   \sum_{\vec k\in {\mathbb Z}^m} \sum_{\beta: D_i\cdot \beta=k_i+r_i}N_{\tau,\vec r, \vec{\mathbf b}, -\vec{\mathbf{b}}+\vec k}^\beta t^{\beta} x^{-\vec k},
    \end{align}
with
\[
N_{\tau,\vec r, \vec{\mathbf b}, -\vec{\mathbf{b}}+\vec k}^\beta=\sum_{l\geq 0}\frac{1}{l!}\langle \tilde{[1]}_{\vec r},\tau,\ldots,\tau, [1]_{\vec{\mathbf b}}, [\on{pt}]_{-\vec{\mathbf{b}}+\vec k}\rangle_{0,l+3,\beta}^{(X,D)},
\]
where the last two markings are mid-age markings along $D_i$ for $i\in I_\sigma$.  
\end{definition}

The LG potential of a semi-Fano toric variety $X$ is defined as
\[
W=\sum_{i=1}^m x_i.
\]
The potential obtained from the Gross--Siebert program agrees with it. \begin{proposition}
    For a toric variety $X$ and its full toric boundary $D=\sum_{i=1}^m D_i$, the relative mirror map (\ref{mirror-map}) is
trivial. Therefore, we have
\[
W=\sum_{i=1}^m \vartheta_{\vec e_i}=\sum_{i=1}^{m} x_i.
\]
\end{proposition}

\begin{proof}
We can consider the multi-root stack $X_{D,\vec r}$ associated with the toric pair $(X,D)$. Then $X_{D,\vec r}$ is a toric orbifold and the $I$-function was given in \cite{CCIT15}. Taking the limit $\vec r\rightarrow \infty$, the $I$-function simplifies to
\[
I_{(X,D)}(y,z)=z e^{t/z}\sum_{\beta\NE(X)} y^\beta\prod_{i: D_i\cdot\beta>0}\frac{1}{D_i+D_i\cdot\beta z}[1]_{-D\cdot\beta}.
\]
Because $D_{D\cdot\beta}=\cap_{i: D_i\cdot\beta\neq 0}D_i=\emptyset$ in the toric setting, we must have $\beta=0$ and  
\[
I_{(X,D)}(y,z)=ze^{t/z}.
\]
We can consider some extended $I$-function here. For the theta function, we take the extended data to be
\[
S=\{\vec e_i,\vec{\mathbf b}\},
\]
where $\mathbf b_i$ are mid-ages along $D_i$ and $D_{\vec{\mathbf b}}$ is a torus fixed point $X_\sigma$ corresponding to a maximal cone $\sigma$. Let $I_\sigma\subset \{1,\ldots, m\}$ be the index set that corresponds to the maximal cone $\sigma$. 

We think of $\mathbf b_i$ as a very large positive contact and $-\mathbf b_i$ as a very large negative contact. If we think of $\mathbf b_i$ as infinity, then we can write
\[
I^S_{(X,D)}(y,z)=z e^{t/z}\sum_{\beta\NE(X),l_i,l\geq 0} y^\beta\prod_{i: D_i\cdot\beta>0}\frac{1}{D_i+D_i\cdot\beta z}[1]_{-D\cdot\beta+l_ie_i+l\vec{\mathbf b}}x_{e_i}^{l_i}x_{\vec{\mathbf b}}^l,
\]
where $x_{e_i}$ and $x_{\vec{\mathbf b}}$ are variables corresponding to the extended data $\{\vec e_i,\vec{\mathbf b}\}$.

The only non-trivial term is when $D_i\cdot\beta=l_i$ and $D_j\cdot\beta=0$ for $j\not\in I_\sigma\cup \{i\}$. For the theta function $\vartheta_{\vec e_i}$, we need $l_i=1$. In the $S$-extended $I$-function, there is only one curve class $\beta_{i,\sigma}$ that gives the non-trivial term and the coefficient that corresponds to the theta function is $\frac{q^{\beta_{i,\sigma}}}{\prod_{j\in I_\sigma} x_j^{D_j\cdot\beta_{i,\sigma}}}=x_i$. It is also straightforward to see that the relative mirror map is trivial. We simply have
\[
\vartheta_{\vec e_i}=x_i=\frac{q^{\beta_{i,\sigma}}}{\prod_{j\in I_\sigma} x_j^{D_j\cdot\beta_{i,\sigma}}}.
\]

\end{proof}

\section{Instanton corrections of semi-Fano toric varieties from relative Gromov--Witten invariants}\label{sec:instanton}

In this section, we show that, when $X$ is a toric variety, the invariants (\ref{1-pt-rel-inv}) also coincide with the instanton corrections computed in \cite{CLLT}.

The potential from intrinsic mirror symmetry is different from the instanton corrected potential \cite{CLLT}.  In the Gross--Siebert program, one can compute terms of the instanton corrected potential up to a certain degree by using scattering diagram computation, see, for example, \cite{GRZ}. For surfaces, it may be possible to obtain a closed formula this way, but we do not know how it works in general using the scattering diagram. Now we explain how the instanton corrections naturally appear in our setting.

Let $D=\sum_{i=1}^m D_i$ be the toric boundary of $X$. Recall that the relative mirror theorem comes with mirror maps. In the toric case, the relative mirror map is trivial.

In Theorem \ref{thm-enumerative-meaning-rel}, we show that the mirror maps in $D_i$ are in terms of relative invariants:
\begin{align*}
1+\delta_i^{\on{rel}}(q)=1+\sum_{\beta\in \NE(D_i)}\langle [\on{pt}]_1\rangle_{0,1,\beta+(D_i\cdot\beta+1)f}^{(Y_i,D_{i0})}q^\beta q_i^{D_i\cdot\beta}.
\end{align*}

Now we explain how this is related to the instanton corrections (open Gromov--Witten invariants) of $X$ in the toric case. Recall that $Y_i$ as a compactification of $N_{D_i}$ is also a semi-Fano toric variety (see \cite{CCLT}*{Proposition 6.3}) and $D_{i0}\subset Y_{i}$ is a toric invariant divisor. The root stack $Y_{i, (D_{i0},r)}$ is a toric Deligne--Mumford stack. Therefore, we know the $I$-function of $Y_{i, (D_{i0},r)}$ from \cite{CCIT15}. Taking the limit $r\rightarrow \infty$, we can also write the $I$-function of $(Y_i, D_{i0})$ as follows
\begin{equation}\label{I-func-rel-toric}
\begin{split}
I_{(Y_i,D_{i0})}(y,z)=ze^{\tau_{0,2}/z}\sum_{\beta\in \on{NE}(D_i), n_i\geq D_i\cdot\beta}&y^{\beta}y_i^{n_i}\left(\prod_{j=1,j\neq i}^{m}\frac{\prod_{a\leq 0}({D}_j+az)}{\prod_{a \leq D_j\cdot \beta}({D}_j+az)}\right)\frac{\prod_{a\leq 0}(h_i+az)}{\prod_{a\leq n_i}(h_i+az)}\\
&\cdot\left(\prod_{\text{if }n_i>D_i\cdot\beta}\frac{1}{h_i-D_i+(n_i-D_i\cdot\beta)z}\right)[1]_{-n_i+D_i\cdot\beta},
\end{split}
\end{equation}
where $D_j$'s here are the restrictions of $D_j$ to $D_i$. That is, we write $D_j|_{D_i}$ as $D_j$ by abuse of notation. So some of these hypergeometric factors will be zero if the restrictions of the divisors are zero.

\begin{theorem}\label{thm-open-closed}
For semi-Fano toric varieties, we have the following open-closed duality:
\[
1+\delta_i^{\on{rel}}(q)=\exp\left(-g_i(y)\right)=1+\delta_i^{\on{open}}(q),
\]
where $q$ and $y$ are related via the change of variables (\ref{toric-mirror map}) and 
\[
g_i(y)=\sum_{\substack{(K_{D_i}-D_i)\cdot \beta=0,D_i\cdot \beta<0\\ D_j\cdot \beta\geq 0, \forall j\neq i}} \frac{(-1)^{D_i\cdot\beta-1}(-D_i\cdot \beta-1)!}{\prod_{j=1, j\neq i}^m (D_j\cdot \beta)!}y^\beta.
\]

\end{theorem}
\begin{proof}
%The computation is similar to the computation in \cite{You20}, but we do not assume that $N_{D_i}$ is toric Calabi--Yau. We briefly explain the computation here. 
As we computed in Section \ref{sec:mirror-map-rel}, the invariants  (\ref{1-pt-rel-inv}) are  the $z^{-1}$-coefficient of the $J$-function of $(Y_i,D_{i0})$ that takes value in $H^0(D_{i0})\subset \mathfrak H_{-1}$. 

Now we consider the $I$-function (\ref{I-func-rel-toric}). We first compute the mirror map for this $I$-function. By direct computation, the hypergeometric factor can be written as
\[
\frac{\prod_{a\leq 0}({D}_j+az)}{\prod_{a \leq D_j\cdot \beta}({D}_j+az)}=z^{-D_j\cdot\beta}\frac{\prod_{a\leq 0}({D}_j/z+a)}{\prod_{a \leq D_j\cdot \beta}({D}_j/z+a)}.
\]
If $D_j\cdot\beta<0$,
\[
\frac{\prod_{a\leq 0}({D}_j/z+a)}{\prod_{a \leq D_j\cdot \beta}({D}_j/z+a)}=\prod_{D_j\cdot\beta<a\leq 0}({D}_j/z+a)=\frac{D_j}{z}\prod_{D_j\cdot\beta<a< 0}({D}_j/z+a).
\]
As $n_i>D_i\cdot\beta$, we also have an extra factor
\[
\frac{1}{h_i-D_i+(n_i-D_i\cdot\beta)z}=\frac{1}{z}\frac{1}{(h_i-D_i)/z+(n_i-D_i\cdot\beta)}.
\]
Furthermore,
\begin{align*}
& \left(\prod_{j=1,j\neq i}^{m}\frac{\prod_{a\leq 0}({D}_j+az)}{\prod_{a \leq D_j\cdot \beta}({D}_j+az)}\right)\frac{\prod_{a\leq 0}(h_i+az)}{\prod_{a\leq n_i}(h_i+az)}\\
=& z^{(K_{D_i})\cdot\beta-n_i}\left(\prod_{j=1,j\neq i}^{m}\frac{\prod_{a\leq 0}({D}_j/z+a)}{\prod_{a \leq D_j\cdot \beta}({D}_j/z+a)}\right)\frac{\prod_{a\leq 0}((h_i+{D}_i)/z+a)}{\prod_{a\leq n_i+D_i\cdot\beta}((h_i+{D}_i)/z+a)}.
\end{align*}

Because $X$ is semi-Fano, we have $(K_{D_i})\cdot\beta-n_i\leq (K_{D_i}-D_i)\cdot\beta\leq 0$ by adjunction. We also have $n_i\geq D_i\cdot\beta$ as $h$ is nef. The $I$-function (\ref{I-func-rel-toric}) is of the form (note that we have another prefactor $z$ in (\ref{I-func-rel-toric})):
\[
I_{(Y_i,D_{i0})}(y,z)=z+\tau(y)+ O(z^{-1}).
\]
The $z^{0}$-coefficient $\tau(y)$ is the mirror map. We have $z^{0}$-coefficient only when
\[
(K_{D_i}-D_i)\cdot\beta=0, \quad n_i=D_i\cdot\beta, \quad \text{and } \#\{j: D_j\cdot \beta<0\}=1.
\]
Therefore, we have
\[
\tau(y)=\sum_{a=1}^{\mathrm r}  p_a \log y_a+\sum_{k}{D}_k\sum_{\substack{(K_{D_i}-D_i)\cdot \beta=0,D_k\cdot \beta<0\\ D_j\cdot \beta\geq 0, \forall j\neq k}} \frac{(-1)^{-D_k\cdot\beta-1}(-D_k\cdot \beta-1)!}{\prod_{j=1, j\neq k}^m (D_j\cdot \beta)!}y^\beta.
\]

 The mirror map for the variable $q_i$ and $y_i$ is the following change of coordinates
\[
\log q_i= \log y_i+g_i(y),
\]
where
\[
g_i(y)=\sum_{\substack{(K_{D_i}-D_i)\cdot \beta=0,D_i\cdot \beta<0\\ D_j\cdot \beta\geq 0, \forall j\neq i}} \frac{(-1)^{-D_i\cdot\beta-1}(-D_i\cdot \beta-1)!}{\prod_{j=1, j\neq i}^m (D_j\cdot \beta)!}y^\beta.
\]

To compute the invariant (\ref{1-pt-rel-inv}), we need to extract the $z^{-1}$-coefficient of the $I$-function (\ref{I-func-rel-toric}) of $(Y_i,D_{i0})$ that takes value in $H^0(D_{i0})\in \mathfrak H_{-1}$. Then we need to have $n_i=1$. Furthermore, we need
\[
(\sum_{j=1}^m D_j)\cdot\beta=0 \text{ and } D_j\cdot\beta\geq 0 \forall j.
\]
This implies $D_j\cdot\beta=0$ for all $j$. Therefore, the coefficient of the $I$-function is just
\[
y_i.
\]

In conclusion, the mirror theorem implies
\[
 q_i+\sum_{\beta\in \NE(D_i)}\langle [\on{pt}]_1\rangle_{0,1,\beta+f}^{(Y_i,D_{i0})}q^\beta q_i^{D_i\cdot\beta+1}=y_i.
\]

Therefore, we have
\begin{align*}
    1+\sum_{\beta\in \NE(D_i)}\langle [\on{pt}]_1\rangle_{0,1,\beta+f}^{(Y_i,D_{i0})}q^\beta q_i^{D_i\cdot\beta}=y_i/q_i=\exp\left(-g_i(y)\right).
\end{align*}

\end{proof}

\begin{remark}
    Note that the mirror map (\ref{toric-mirror map}) and the mirror map (\ref{mirror-map-q-y}) are not the same, as we consider different $I$-functions for $(Y_{i},D_{i0})$. To relate them, we need to replace the $J$-function of $D_i$ by the toric $I$-function of $D_i$ and take into account the mirror map for the toric variety $D_i$.
\end{remark}

We consider the theta function
\[
\tilde{\vartheta}_{\vec e_i}:=\left(1+\delta_i^{\on{rel}}(q)\right)\vartheta_{\vec e_i},
\]
and the corrected potential 
\[
\tilde W=\sum_{i=1}^m\tilde{\vartheta}_{\vec e_i}=\left(1+\delta_i^{\on{rel}}(q)\right)\vartheta_{\vec e_i}.
\]

We have the following result.
\begin{theorem}\label{thm-corrected-potential}
For a semi-Fano toric variety $X$. The potential
\[
\tilde W:=\sum_{i=1}^m\tilde{\vartheta}_{\vec e_i}
\]
coincides with the instanton corrected potential in \cite{CLLT}.
\end{theorem}

\section{Toric mirror symmetry revisit}\label{sec:toric-revisit}

In this section, we explain how the relative mirror theorem for toric pairs is compatible with the toric mirror theorem of Givental \cite{Givental98}. The reason why the mirror maps associated with $D_i$ are required in the relative mirror theorem is also clear here.

Let $X$ be a semi-Fano toric variety and $D=\sum_{i=1}^m D_i$ be its full toric boundary divisor. We can state the relative mirror theorem for $(X,D)$ as follows.
\begin{align*}
&J_{(X,D)}(\tau,z)\\
=&\sum_{\beta\in \NE(X)} J_X(\tau_D,z)\prod_{i=1}^m \frac{\prod_{a\leq D_i\cdot\beta}(D_i+az)}{\prod_{a\leq 0}(D_i+az)}y^\beta \prod_{i: D_i\cdot\beta>0}\frac{1}{D_i+D_i\cdot\beta z}[1]_{-D\cdot\beta},
\end{align*}
where $[1]_{-D\cdot\beta}\in H^*(\cap_{i: D_i\cdot\beta\neq 0}D_i)$. In the toric setting, we have $\cap_{i: D_i\cdot\beta\neq 0}D_i=\emptyset$. Hence, the non-extended $I$-function is trivial. But we can consider the extended data:
\[
S=\{\vec e_i\}_{i=1}^m.
\]
The $S$-extended $I$-function of $(X,D)$ is
\begin{equation}\label{extended-rel-I-func-1}
\begin{split}
&\sum_{\beta\in \on{NE}(X)} \sum_{(l_1,\ldots,l_m)\in (\mathbb Z_{\geq 0})^m}\frac{J_{X, \beta}(\tau_D,z)y^{\beta}\prod_{i=1}^m x_{\vec e_i}^{l_i}}{z^{\sum_{i=1}^k l_i}\prod_{i=1}^k (l_i!)}\\
&\cdot\prod_{j=1}^m\frac{\prod_{ a\leq D_j\cdot\beta}(D_j+az)}{\prod_{ a\leq 0}(D_j+az)}\prod_{j: D_j\cdot\beta-l_j>0}\frac{1}{(D_j+(D_j\cdot\beta-l_j)z)} \cdot [1]_{ (-D_1\cdot\beta+l_1,\ldots, -D_m\cdot\beta+l_m)}.
\end{split}
\end{equation}
In this case, the relative mirror map is trivial.
We consider the orbifold invariants of the form
\[
\langle [\gamma]_{D\cdot\beta-\sum_{i: D_i\cdot\beta>0} D_i\cdot\beta e_i}\bar{\psi}^a,\prod_{i: D_i\cdot\beta>0} [1]_{\vec e_i}^{D_i\cdot\beta}\rangle_{0,1+\sum_{i: D_i\cdot\beta>0} D_i\cdot\beta,\beta}^{(X,D)}.
\]
This equals the corresponding coefficient of the extended $I$-function
\begin{align*}
J_{X,\beta}(\tau_D,z)\prod_{j=1}^m\frac{\prod_{ a\leq  D_j\cdot\beta}(D_j+az)}{\prod_{ a\leq0}(D_j+az)}.\\
\end{align*}
On the other hand,
we notice that these orbifold invariants of $(X,D)$ are trivial. This is because these orbifold invariants can be computed from the $I$-function of the corresponding root stacks. We consider the coefficient of the $I$-function with $l_j\geq D_j\cdot\beta$ and $l_j=0$ if $D_j\cdot\beta\leq 0$. When taking the limit of the roots to infinity, the $I$-function of the toric pair $(X,D)$ is trivial. Therefore, we must have $\beta=0$ and the orbifold invariants of $(X,D)$ only contribute to the factor $\exp(\sum p_i \log y_i)$ for $\tau=\sum p_i \log y_i$.

Putting these together, we can rewrite the $J$-function of $X$ (together with the mirror map $\tau_D$) in terms of the hypergeometric series
\begin{align*}
J_{X,\beta}(\tau_D,z)= \exp(\sum p_i \log y_i)\prod_{j=1}^m\frac{\prod_{ a\leq 0}(D_j+az)}{\prod_{ a\leq D_j\cdot\beta}(D_j+az)}.\\
\end{align*}
Therefore,
\[
J_{X}(\tau_D,z)=\exp(\sum p_i \log y_i)\sum_{\beta \in NE(X)} \prod_{j=1}^m\frac{\prod_{ a\leq 0}(D_j+az)}{\prod_{ a\leq D_j\cdot\beta}(D_j+az)}y^\beta.
\]
This is precisely the mirror theorem for toric varieties proved in \cite{Givental98}. The mirror map $\tau_D$ in $J_X(\tau_D,z)$ coincides with the mirror map for the toric variety $X$ in \cite{Givental98}. If $X$ is Fano, then the mirror map is trivial.

\begin{remark}
    This explains how relative mirror symmetry is consistent with the (absolute) mirror symmetry in the toric setting. This is not a new proof of the mirror theorem for toric varieties because in the process we have been using the toric mirror theorems \cite{Givental98}, \cite{Brown}, \cite{JTY} in order to prove the relative mirror theorem. 

However, our result applies to the non-toric case as well. We can follow the same process to write the $I$-function of $X$ in terms of a hypergeometric modification of the $J$-function of an snc log Calabi--Yau pair $(X,D)$. The hypergeometric modification, the $I$-function, as well as the mirror map, depends on the choice of the snc divisor $D$. From the point of view of the relative mirror symmetry, we also have a nice geometric explanation of the mirror map in terms of the degeneration contributions (relative invariants). The mirror map hence can naturally be viewed as an algebro-geometric version of disk counting. See Section \ref{sec:mirror-map-rel} and Section \ref{sec:instanton}.
\end{remark}

\bibliographystyle{amsxport}
\bibliography{main}

\end{document}